\documentclass[12pt]{amsart}

\usepackage{amsmath,amssymb,amsthm}
\usepackage[margin=1.1in]{geometry}
\usepackage[colorlinks=true,linkcolor=blue,citecolor=blue]{hyperref}

\numberwithin{equation}{section}

\newtheorem{theorem}{Theorem}[section]
\newtheorem{proposition}[theorem]{Proposition}
\newtheorem{lemma}[theorem]{Lemma}
\newtheorem{corollary}[theorem]{Corollary}
\theoremstyle{definition}

\newtheorem{example}[theorem]{Example}
\theoremstyle{remark}

\newtheorem*{remark*}{Remark}
\newtheorem{question}[theorem]{Question}

\begin{document}
\title[Retracts of doubles]{A note on retracts of doubles of free groups}
\author{Jianchun Wu}
\thanks{The author is partially supported by National Natural Science Foundation of China (No. 12271385).}
\address{Department of Mathematics, Soochow University, Suzhou 215006, CHINA}
\email{wujianchun@suda.edu.cn}



\begin{abstract}
Let $F$ be a finitely generated free group of rank at least two, and let $u\in F$
be neither trivial nor a proper power. We show that every retract of the double
$D=F*_{\langle u\rangle}F'$ is of exactly one of the following types: $D$ itself;
a proper free subgroup; or a proper subgroup of the form
$P*_{\langle w\rangle}Q$ with $P$ and $Q$ finitely generated free and $w$ a
conjugate of $u$ that is primitive in neither $P$ nor $Q$. The last type occurs
when $u$ lies in a proper free factor in which it is not primitive; whether
it can occur when $u$ lies in no proper free factor is open.
\end{abstract}
\maketitle

\section{Introduction}\label{sec:intro}

A \emph{double} of a free group is the amalgam
\[
D=F*_{\langle u\rangle}F'
\]
of two copies of a finitely generated free group $F$ of rank at least two over
the cyclic subgroup $\langle u\rangle$ generated by a nontrivial
element $u\in F$. Throughout, we assume that $u$ is not a proper power. Then
$D$ is torsion-free and hyperbolic (Proposition~\ref{prop:hyper}).

A \emph{retract} of a group $G$ is the image of an idempotent endomorphism of
$G$, equivalently the fixed subgroup of such an endomorphism. Every retract of
a free group is free. Doubles are the most basic torsion-free hyperbolic groups
with a one-edge cyclic splitting, so they are the simplest case beyond free
groups. Their retracts turn out to be more varied; this note describes them.

The Karrass--Solitar subgroup theorem describes arbitrary subgroups of $D$. By
Corollary~\ref{cor:KPS}, every subgroup $H\leq D$ is the fundamental group of a
graph of groups whose vertex groups are the intersections of $H$ with conjugates
of $F$ and $F'$, hence free, and whose edge groups are the intersections of $H$
with conjugates of $\langle u\rangle$, hence trivial or infinite cyclic. Every
subgroup of $D$ is therefore a graph of free groups with cyclic edge groups.
Such groups form a large, unstructured family, and retracts form a very special
subfamily of it.

The classification is as follows (Theorem~\ref{thm:structureA}). Every retract
of $D$ is of exactly one of three types: $D$ itself; a proper free subgroup; or
a proper subgroup of the form $P*_{\langle w\rangle}Q$ with $P$ and $Q$ finitely
generated free and $w$ a conjugate of $u$ that is primitive in neither $P$ nor
$Q$.

The idea of the proof is as follows. By Proposition~\ref{prop:dichotomy}, a retract either
meets no conjugate of $\langle u\rangle$, in which case it is free, or contains
a conjugate of $u$.
In the second case, after conjugating, we may assume that $u\in H$.
Using uniqueness of roots in a torsion-free hyperbolic group
(Lemma~\ref{lem:rootunique}), Lemma~\ref{lem:transmission} then shows that the
action of $H$ on the Bass--Serre tree of $D$ has exactly one orbit of edges
with nontrivial stabilizer. The quotient is a finite bipartite graph without
loops, and the induced splitting has a single nontrivial edge, with edge
group $\langle u\rangle$ and vertex groups read off from $H\cap F$ and
$H\cap F'$. Thus $H=P*_{\langle u\rangle}Q$ with $P$ and $Q$ finitely generated
free (Proposition~\ref{prop:shape}).

The third type does occur: Example~\ref{ex:freefactor} shows that if $u$ lies in
a proper free factor $F_0$ of $F$ in which it is not primitive, then
$F_0*_{\langle u\rangle}F_0'$ is a non-free retract of $D$.
Question~\ref{q:irreducible} asks whether every double with $u$ in no proper
free factor has all proper retracts free.

\section{Preliminaries}\label{sec:prelim}

For a graph $X$, we write $V(X)$ and $E(X)$ for its vertex and edge sets; each
edge is counted once and carries a fixed orientation.

A \emph{graph of groups} $(\mathcal G,Y)$ consists of a connected graph $Y$, a
group $G_v$ for each vertex $v$, a group $G_e$ for each edge $e$, and injective
homomorphisms $\alpha_e\colon G_e\to G_{o(e)}$ and
$\beta_e\colon G_e\to G_{t(e)}$, where $o(e)$ and $t(e)$ are the initial and
terminal vertices of $e$. If $Y$ is a tree, we call
$(\mathcal G,Y)$ a \emph{tree of groups}.

The \emph{fundamental group} $\pi_1(\mathcal G,Y)$ is generated by the groups
$G_v$, one for each vertex $v$ of $Y$, and by one stable letter $t_e$ for each
edge $e$ outside a chosen spanning tree $Y_0\subseteq Y$, subject to the relations
within the groups $G_v$ and to
\begin{alignat*}{2}
\alpha_e(a)&=\beta_e(a)&\qquad&(a\in G_e,\ e\in E(Y_0)),\\
t_e\alpha_e(a)t_e^{-1}&=\beta_e(a)&\qquad&(a\in G_e,\ e\notin E(Y_0)).
\end{alignat*}
A different spanning tree gives an isomorphic group
\cite[I.5.1, Proposition~20]{Ser80}, so
$\pi_1(\mathcal G,Y)$ is well defined up to isomorphism. We regard each $G_v$
as a subgroup of $\pi_1(\mathcal G,Y)$, and each $G_e$ as the subgroup
$\alpha_e(G_e)$.

We shall use the following standard theorem of Bass and Serre, which relates
graphs of groups to actions on trees; see \cite[I.5]{Ser80}, and \cite{Bas93} for the
covering-theoretic proof.

\begin{theorem}[Bass--Serre]\label{thm:basstree}
Let $(\mathcal G,Y)$ be a graph of groups with fundamental group $G$. Then there
is a tree $T$, the \emph{Bass--Serre tree} of $(\mathcal G,Y)$, on which $G$ acts
without inversions, such that $T/G=Y$; the vertex stabilizers are the conjugates
of the groups $G_v$, and the edge stabilizers are the conjugates of the groups
$G_e$.

Conversely, if a group $G$ acts on a nonempty tree $T$ without inversions,
then $G$ is the fundamental group of a graph of groups on $Y:=G\backslash T$,
constructed as follows. Lift a spanning tree $Y_0\subseteq Y$ to a subtree
$\widetilde{Y_0}\subseteq T$. For each edge of $Y$ outside $Y_0$, choose a lift
whose initial endpoint lies in $\widetilde{Y_0}$. Take as vertex groups the
stabilizers of the vertices of $\widetilde{Y_0}$, and as edge groups the
stabilizers of the chosen edge lifts. The edge maps are the inclusions, except
that for an edge outside $Y_0$ the terminal map is the inclusion after
conjugating the stabilizer of the terminal endpoint to the stabilizer of the
chosen lift of the terminal vertex.
\end{theorem}

\begin{corollary}\label{cor:KPS}
Let $G=\pi_1(\mathcal G,Y)$, let $T$ be the Bass--Serre tree, and let $H\leq G$.
Then $H$ acts on $T$ without inversions. Let $T_H\subseteq T$ be a nonempty
$H$-invariant subtree and put $Y_H:=H\backslash T_H$. Then
\[
H\;\cong\;\pi_1\bigl(\mathcal G_H,Y_H\bigr),
\]
where $\mathcal G_H$ is a graph of groups on $Y_H$ whose vertex groups are the
intersections of $H$ with conjugates of the groups $G_v$, and whose edge groups
are the intersections of $H$ with conjugates of the groups $G_e$.
\end{corollary}

\begin{proof}
Since $G$ acts on $T$ without inversions, so does $H$ on $T_H$.
Applying the second half of Theorem~\ref{thm:basstree} to this action, we obtain
a graph of groups on $Y_H$ with fundamental group $H$. Its vertex and edge groups
are the stabilizers of the vertices and edges of $T_H$ chosen in that
construction.
By the first half of Theorem~\ref{thm:basstree}, a vertex of $T_H$ has stabilizer
$gG_vg^{-1}$ for some vertex $v$ of $Y$ and some $g\in G$, so its $H$-stabilizer
is $H\cap gG_vg^{-1}$, and similarly for edges. This is the subgroup theorem of
Karrass--Solitar \cite{KS70,KS71}.
\end{proof}

If $H$ is a retract of a group $G$, a homomorphism $\psi\colon G\to H$ with
$\psi|_H=\mathrm{id}_H$ is called a \emph{retraction} onto $H$. Throughout,
$C_G(x)$ denotes the centralizer of $x$ in $G$; when $G$ acts on a tree,
$\mathrm{Stab}_G(p)$ denotes the stabilizer of a vertex or edge $p$.

\begin{lemma}\label{lem:rootunique}
Let $G$ be torsion-free and hyperbolic, let $x,y\in G$, and let $k\neq0$. If
$x^k=y^k$, then $x=y$.
\end{lemma}

\begin{proof}
Put $z=x^k=y^k$. If $x=1$, then $y^k=1$ and hence $y=1$. Otherwise $z\neq1$
has infinite order, and both $x$ and $y$ lie in $C_G(z)$. The centralizer of an
element of infinite order in a hyperbolic group is virtually cyclic
\cite[III.$\Gamma$.Corollary 3.10]{BH99}. An infinite virtually cyclic group
has a finite normal subgroup $N$ with quotient infinite cyclic or infinite
dihedral \cite[Lemma 11.4]{Hem04}. Since $C_G(z)$ is torsion-free, $N$ is
trivial. If the quotient were infinite dihedral, then $C_G(z)$ itself would be
infinite dihedral, which has torsion. Hence $C_G(z)$ is infinite cyclic.
Write $C_G(z)=\langle c\rangle$, $x=c^a$ and $y=c^b$. Then $c^{ak}=c^{bk}$, and
$k\neq0$ forces $a=b$.
\end{proof}

\begin{lemma}\label{lem:transmission}
Let $G$ be torsion-free and hyperbolic, let $H$ be a retract of $G$, and let
$v\in H\setminus\{1\}$. If $gv^kg^{-1}\in H$ for some $g\in G$ and some
$k\neq0$, then $g\in H$.
\end{lemma}

\begin{proof}
Let $\psi\colon G\twoheadrightarrow H$ be a retraction, let $h=gv^kg^{-1}\in H$,
and put $z=g^{-1}\psi(g)$, so that $\psi(g)=gz$. Since $\psi(g)\in H$, we have
$g\in H$ if and only if $z=1$; it suffices to prove $z=1$. 

Since $\psi$ fixes
$H$, applying $\psi$ to $h$ gives $gv^kg^{-1}=\psi(g)v^k\psi(g)^{-1}$, hence
$zv^kz^{-1}=v^k$ and $z\in C_G(v^k)$. Also
$\psi(z)=\psi(g)^{-1}\psi(\psi(g))=1$.

As in the proof of Lemma~\ref{lem:rootunique}, $C_G(v^k)$ is infinite cyclic;
write $C_G(v^k)=\langle c\rangle$. Since $v\in C_G(v^k)$, write $v=c^m$ with
$m\neq0$. Then $\psi(c)^m=\psi(c^m)=\psi(v)=v=c^m$, and
Lemma~\ref{lem:rootunique} gives $\psi(c)=c$. Hence $\psi$ fixes every element
of $C_G(v^k)$, in particular $z$. Thus $z=\psi(z)=1$, so $\psi(g)=g$ and
$g\in H$.
\end{proof}

\section{Retracts of a double}\label{sec:structure}

Let $F$ be a finitely generated free group of rank at least two, and let
$u\in F$ be neither trivial nor a proper power. Let $F'$ be an isomorphic copy
of $F$, and let $u'$ be the image of $u$. Put
\[
D=F*_{\langle u\rangle}F',
\]
the \emph{double} of $F$ along $u$, in which $\langle u\rangle$ is identified
with $\langle u'\rangle$. Put $U:=\langle u\rangle\leq D$. The following lemma,
due to Shenitzer \cite{Shen55} (see also \cite[Theorem~1.1]{Cas17}), shows
that $D$ is free if and only if $U$ is a free factor of $F$ (equivalently, of
$F'$), that is, when $u$ is primitive in $F$.

\begin{lemma}\label{lem:freeamalgam}
Let $A$ and $B$ be finitely generated free groups and let $C$ be an infinite
cyclic subgroup of both. Then $A*_CB$ is free if and only if $C$ is a free
factor of $A$ or of $B$.
\end{lemma}

Let $Y_D$ be the graph with two vertices $v$ and $v'$ joined by a single edge
$e_0$, and let $\mathcal D$ be the graph of groups on $Y_D$ with vertex groups
$F$ at $v$ and $F'$ at $v'$, edge group $U$ at $e_0$, and edge maps the
inclusions of $U$ in $F$ and in $F'$. Then
\[
D=\pi_1(\mathcal D,Y_D).
\]
Let $T_D$ be the Bass--Serre tree of $(\mathcal D,Y_D)$, and let $\tilde e_0$ be
the lift of $e_0$ whose endpoints are the vertices $\tilde v$ and $\tilde v'$ of
$T_D$ fixed by $F$ and by $F'$. Since the images of $u$ and $u'$ coincide in $D$
and lie in $F\cap F'=U$, the element $u$ fixes both $\tilde v$ and $\tilde v'$
and hence $\tilde e_0$.

\begin{proposition}\label{prop:hyper}
The group $D$ is torsion-free and hyperbolic.
\end{proposition}

\begin{proof}
The element $u$ is neither trivial nor a proper power, so $U$ is infinite
cyclic, hence virtually cyclic. A cyclic subgroup of $F$ that properly contains
$U$ is generated by a proper root of $u$, and $u$ has none. Hence $U$ is maximal
cyclic in $F$, and likewise in $F'$.

The factors $F$ and $F'$ are free, hence hyperbolic; in the terminology of
\cite{BF92}, they are negatively curved. It is well known that maximal cyclic
subgroups of free groups are malnormal. Hence for every $x\in F\setminus U$ the
only $c\in U$ with $xcx^{-1}\in U$ is $c=1$, and the same holds in $F'$. Thus,
with $A=F$, $B=F'$, and $C=U$,
condition (2)(a) of the corollary on free products over virtually cyclic groups
in \cite[Section~7]{BF92} (see also the addendum \cite{BF96}) holds, and
$D=F*_UF'$ is negatively curved, that is, hyperbolic.

For torsion-freeness, Theorem~\ref{thm:basstree} shows that $D$ acts on $T_D$
without inversions. Every automorphism of a tree either fixes a vertex, inverts
an edge, or translates along a line \cite[Chapter~I]{Ser80}. A finite-order element
cannot translate, and inversions are excluded, so it fixes a vertex. Its
stabilizer is a conjugate of $F$ or of $F'$, and both groups are torsion-free;
hence the element is trivial.
\end{proof}

For a retract $H\leq D$ containing $u$, let $T_H\leq T_D$ be the smallest
$H$-invariant subtree containing $\tilde e_0$, and put $Y_H:=H\backslash T_H$.
For a vertex or edge $p$ of $T_H$ we write $\bar p$ for its image in $Y_H$; in
particular, $\bar e_0$ is the image of $\tilde e_0$, and its endpoints $\bar v$
and $\bar v'$ are the images of the endpoints $\tilde v$ and $\tilde v'$ of
$\tilde e_0$.

\begin{proposition}\label{prop:shape}
Let $H\leq D$ be a retract containing $u$. Then:
\begin{enumerate}
\item exactly one $H$-orbit of edges of $T_D$ has nontrivial $H$-stabilizer,
namely $H\cdot\tilde e_0$, and the $H$-stabilizer of $\tilde e_0$ is
$\langle u\rangle$;
\item $Y_H$ is a finite bipartite graph without loops; in particular, $\bar v$
and $\bar v'$ are distinct;
\item $H=P*_{\langle u\rangle}Q$ with $P$ and $Q$ finitely generated free, and
the vertex groups of $Y_H$ at $\bar v$ and at $\bar v'$ may be taken to be
$H\cap F$ and $H\cap F'$.
\end{enumerate}
\end{proposition}

\begin{proof}
The edge $\tilde e_0$ projects to the edge $e_0$ of $(\mathcal D,Y_D)$, whose
edge group is $U=\langle u\rangle$. Its endpoints are the vertices fixed by $F$
and by $F'$, so
$\mathrm{Stab}_D(\tilde e_0)=F\cap F'=U\leq H$.

(1) Since $D\backslash T_D=Y_D$ has the single edge $e_0$, every edge of $T_D$
has the form $g\tilde e_0$ with $g\in D$, and
\[
\mathrm{Stab}_D(g\tilde e_0)=gUg^{-1}=\langle gug^{-1}\rangle,
\qquad
\mathrm{Stab}_H(g\tilde e_0)=H\cap\langle gug^{-1}\rangle.
\]
Hence $\mathrm{Stab}_H(\tilde e_0)=\langle u\rangle$.

We show that $\mathrm{Stab}_H(g\tilde e_0)\neq\{1\}$ if and only if $g\in H$.
If $g\in H$, then
\[
\mathrm{Stab}_H(g\tilde e_0)=H\cap\langle gug^{-1}\rangle
=\langle gug^{-1}\rangle\neq\{1\}.
\]
Conversely, if $\mathrm{Stab}_H(g\tilde e_0)\neq\{1\}$, choose
$1\neq h\in H\cap\langle gug^{-1}\rangle$; then $h=(gug^{-1})^k=gu^kg^{-1}$
for some $k\neq0$, and Lemma~\ref{lem:transmission}, applied with
$v=u\in H\setminus\{1\}$ and this $g$, gives $g\in H$.
Hence the edges of $T_D$ with nontrivial $H$-stabilizer are exactly those in
the single orbit $H\cdot\tilde e_0=\{g\tilde e_0:g\in H\}$.

(2) The retraction maps the finitely generated group $D$ onto $H$, so $H$ is
finitely generated. Let $S$ be a finite symmetric generating set of $H$, and let
$X$ be the smallest subtree of $T_D$ containing $\tilde e_0$
and $s\cdot\tilde e_0$ for all $s\in S$; it is finite.
For $h=s_1\cdots s_m$ with $s_i\in S$, the edge
$h\tilde e_0$ lies in $s_1\cdots s_{m-1}X$, and the intersection
$s_1\cdots s_{m-1}X\cap s_1\cdots s_mX$ contains
$s_1\cdots s_{m-1}\tilde e_0$, because $\tilde e_0\in X$ and
$\tilde e_0\in s_mX$ (as $s_m^{-1}\in S$). Hence $\bigcup_{h\in H}hX$ is a
connected $H$-invariant subtree of $T_D$ containing $H\cdot\tilde e_0$, so
$T_H\subseteq\bigcup_{h\in H}hX$. Since $S\subseteq H$, we have
$X\subseteq T_H$; since $T_H$ is $H$-invariant, $\bigcup_{h\in H}hX\subseteq T_H$.
Therefore $\bigcup_{h\in H}hX=T_H$, and $Y_H$, being the image of the finite
subtree $X$, is finite.

The vertices of $T_D$ form the two $D$-orbits of $\tilde v$ and of $\tilde v'$,
and every edge is a translate $g\tilde e_0$ of $\tilde e_0$, hence has one
endpoint in each of the two orbits. This bipartition is preserved by $D$, hence
by $H$, so $Y_H$ is bipartite and has no loop; in particular the endpoints
$\tilde v$ and $\tilde v'$ of $\tilde e_0$ have distinct images in $Y_H$.

(3) By Corollary~\ref{cor:KPS}, applied to the action of $H$ on $T_H$, the group
$H$ is the fundamental group of a graph of groups $\mathcal G_H$ on $Y_H$. Its
vertex groups are the intersections of $H$ with conjugates of $F$ and of $F'$,
hence free. Its edge groups are the intersections of $H$ with conjugates of
$U$. By (1), every edge group except that over $\bar e_0$ is trivial, and the
group over $\bar e_0$ is $\langle u\rangle$.

By (2), $\bar e_0$ is not a loop, so there is a spanning tree $Y_0\subseteq Y_H$
containing it. Lift $Y_0$ to a subtree $\widetilde{Y_0}\subseteq T_H$ containing
$\tilde e_0$. The endpoints $\tilde v$ and $\tilde v'$ of $\tilde e_0$ lie in
$\widetilde{Y_0}$, so they are the chosen lifts of $\bar v$ and of $\bar v'$.
By the construction of Theorem~\ref{thm:basstree}, the vertex groups of
$\mathcal G_H$ at $\bar v$ and at $\bar v'$ are $H\cap F$ and $H\cap F'$. The
group of $\bar e_0$ is $\langle u\rangle$, and its two edge maps are the
inclusions.

An edge of $Y_H$ with trivial group contributes no relation to the presentation
of $H$ attached to $Y_0$; if it lies outside $Y_0$, it contributes only a
stable letter. Hence
\[
H\cong\bigl(G_1*_{\langle u\rangle}G_2\bigr)*F_k,
\]
where $G_1$ and $G_2$ are the fundamental groups of the two components of
$Y_0\setminus\bar e_0$, $k=|E(Y_H)|-|V(Y_H)|+1$, and $F_k$ is the free group of
rank $k$. Each component is a tree of groups with trivial edge groups, so $G_1$
and $G_2$ are free products of vertex groups of $\mathcal G_H$, hence free.
Moreover, $G_1$ and $G_2$ contain the vertex groups at $\bar v$ and at $\bar v'$,
respectively, and hence the element $u$. Absorbing the free factor into $G_1$
gives $H\cong(G_1*F_k)*_{\langle u\rangle}G_2$; we may therefore write
$H=P*_{\langle u\rangle}Q$ with $P=G_1*F_k$ and $Q=G_2$; both are free.

Since $H$ is finitely generated, so is $H^{\mathrm{ab}}$. Abelianizing
$H=P*_{\langle u\rangle}Q$ presents $H^{\mathrm{ab}}$ as the quotient of
$P^{\mathrm{ab}}\oplus Q^{\mathrm{ab}}$ by the cyclic subgroup generated by
$(u_P,-u_Q)$, where $u_P$ and $u_Q$ are the images of $u$ in $P^{\mathrm{ab}}$
and $Q^{\mathrm{ab}}$. The kernel $K$ of $P^{\mathrm{ab}}\to H^{\mathrm{ab}}$ is
the intersection of $P^{\mathrm{ab}}$ with $\langle(u_P,-u_Q)\rangle$; since
$Q^{\mathrm{ab}}$ is torsion-free, this intersection lies in $\langle u_P\rangle$,
and $K$ is cyclic. The image $P^{\mathrm{ab}}/K$ is a subgroup of the finitely
generated group $H^{\mathrm{ab}}$, hence finitely generated. An extension of a
finitely generated group by a finitely generated group is finitely generated,
so $P^{\mathrm{ab}}$ is finitely generated. Since $P$ is free, $P$ has finite
rank; likewise $Q$.
\end{proof}

\begin{proposition}\label{prop:dichotomy}
Let $H$ be a retract of $D$. Then either
\begin{enumerate}
\item $H\cap gUg^{-1}=\{1\}$ for every $g\in D$, in which case $H$ is free;
or
\item $H$ contains a conjugate of $u$.
\end{enumerate}
\end{proposition}

\begin{proof}
First suppose that $H\cap gUg^{-1}=\{1\}$ for every $g\in D$. Apply
Corollary~\ref{cor:KPS} to the action of $H$ on $T_D$ and to a nonempty
$H$-invariant subtree, for instance $T_D$ itself. The edge groups of the
resulting splitting are the
subgroups $H\cap gUg^{-1}$, all trivial by hypothesis,
and its vertex groups are subgroups of conjugates of $F$ and of $F'$, hence
free. A graph of groups with trivial edge groups has fundamental group the free
product of its vertex groups with a free group \cite[Chapter~I, Section~5]{Ser80}; hence
$H$ is a free product of free groups, and therefore free.

Now suppose that $H\cap gUg^{-1}\neq\{1\}$ for some $g\in D$, and choose
$1\neq h\in H\cap gUg^{-1}$. Write $w:=gug^{-1}$, so that
$gUg^{-1}=\langle w\rangle$ and $h=w^k$ for some $k\neq0$. Let
$\phi\colon D\twoheadrightarrow H$ be a retraction onto $H$. Since $h\in H$,
$\phi(h)=h$; since $\phi$ is a homomorphism, $\phi(h)=\phi(w)^k$.
Hence $w^k=\phi(w)^k$, and Lemma~\ref{lem:rootunique} gives $w=\phi(w)$. Thus
$w\in H$, so $H$ contains the conjugate $gug^{-1}$ of $u$.
\end{proof}

\begin{theorem}\label{thm:structureA}
Every retract $H$ of $D$ is of exactly one of the following types:
\begin{enumerate}
\item $H=D$;
\item $H$ is a proper free subgroup of $D$;
\item $H$ is proper, and $H=P*_{\langle w\rangle}Q$ where $P$ and $Q$ are
finitely generated free and $w$ is a conjugate of $u$ primitive in neither $P$
nor $Q$.
\end{enumerate}
\end{theorem}

\begin{proof}
If $u$ is primitive in $F$, Lemma~\ref{lem:freeamalgam} makes $D$ free; since
subgroups of free groups are free, every retract is of type (1) or (2).

Assume that $u$ is not primitive in $F$. Then $u'$ is not primitive in $F'$, and
Lemma~\ref{lem:freeamalgam} shows that $D$ is not free. Properness and
Lemma~\ref{lem:freeamalgam} make the three types mutually exclusive, so it
remains to show that every retract is one of them.

Let $H$ be a retract. If $H\cap gUg^{-1}=\{1\}$ for every $g\in D$, then
Proposition~\ref{prop:dichotomy} makes $H$ free; since $D$ is not free,
$H\neq D$, and $H$ is of type (2).

Otherwise Proposition~\ref{prop:dichotomy} shows that $H$ contains a conjugate
$w=zuz^{-1}$ of $u$. Put $H_0:=z^{-1}Hz$, so that $u\in H_0$. A retraction
$\phi\colon D\twoheadrightarrow H$ induces the retraction
$x\mapsto z^{-1}\phi(zxz^{-1})z$ of $D$ onto $H_0$, so
Proposition~\ref{prop:shape} applies to $H_0$.

If $H_0=D$, then $H=D$, of type (1). Otherwise
Proposition~\ref{prop:shape}(3) gives $H_0=P_0*_{\langle u\rangle}Q_0$ with
$P_0,Q_0$ finitely generated free. If $H_0$ is free, then so is $H$; since $D$
is not free, $H\neq D$, and $H$ is of type (2). Otherwise $H_0$ is not free, and
Lemma~\ref{lem:freeamalgam} shows that $u$ is primitive in neither $P_0$ nor
$Q_0$. Conjugating by $z$ preserves primitivity and gives
\[
H=(zP_0z^{-1})*_{\langle w\rangle}(zQ_0z^{-1}),\qquad w=zuz^{-1},
\]
with $w$ primitive in neither $zP_0z^{-1}$ nor $zQ_0z^{-1}$. Since $H_0\neq D$,
the group $H$ is proper, hence of type (3).
\end{proof}

\begin{example}\label{ex:freefactor}
Suppose that $u$ lies in a proper free factor $F_0$ of $F$, so that $F=F_0*K$
with $K\neq1$ and $u\in F_0$. Write $F'=F_0'*K'$; then $u'\in F_0'$, and
\[
D\;\cong\;\bigl(F_0*_{\langle u\rangle}F_0'\bigr)*K*K'.
\]
The natural projection
$D\twoheadrightarrow F_0*_{\langle u\rangle}F_0'$ is a retraction. If $u$ is
not primitive in $F_0$, Lemma~\ref{lem:freeamalgam} shows that this proper
retract is not free, hence is of type (3) of Theorem~\ref{thm:structureA}.
\end{example}

The double of $F_2=\langle a,b\rangle$ along the commutator $[a,b]$ is the
genus-two surface group, all of whose proper retracts are free.\footnote{A
finitely generated subgroup of a surface group is free or of finite index, and
a proper finite-index subgroup has larger first Betti number, so it cannot be
a retract.} Here $u=[a,b]$ lies in no proper free factor of $F_2$. Thus the
following question has an affirmative answer in this case.

\begin{question}\label{q:irreducible}
If $u$ lies in no proper free factor, is every proper retract of $D$ free?
\end{question}

\end{document}